\documentclass[11pt]{article}
\usepackage{mathptmx}
\usepackage{amssymb, amsthm}
\usepackage[papersize={5.5in, 8.5in}, top=0.35in, bottom=0.5in, left=0.35in, right=0.35in]{geometry}
\usepackage{float}
\usepackage{amsmath}
\usepackage{tikz}
\usetikzlibrary{arrows.meta,calc,patterns}
\usepackage{url}
\usepackage[hidelinks]{hyperref}
\hypersetup{
  pdftitle={Bounding the harmonic mean of the packing and covering densities of centrally symmetric convex disks},
  pdfauthor={William Han and Dan Ismailescu}
}
\date{}
\theoremstyle{definition}
\newtheorem{df}{Definition} [section]

\theoremstyle{plain}
\newtheorem{thm}[df]{Theorem}

\DeclareMathOperator{\hm}{hm}

\makeatletter

\newenvironment{figurehere}
  {\def\@captype{figure}}
  {}
\title{\Large{\bf{Bounding the harmonic mean of the packing and covering densities of centrally symmetric convex disks}}}
\author{
William Han\\
Horace Mann School\\
Bronx, NY 10471\\
\texttt{william\_han@horacemann.org}
\and
Dan Ismailescu\\
Mathematics Department\\
Hofstra University\\
Hempstead, NY 11549\\
\texttt{dan.p.ismailescu@hofstra.edu}
}

\tikzset{
  proof outline/.style={draw=brown!75!black,line width=.85pt},
  proof body/.style={draw=green!50!black,line width=.95pt},
  proof midpoint/.style={draw=blue!75!black,line width=.85pt},
  proof cut/.style={draw=red!80!black,line width=.85pt},
  proof dot/.style={circle,fill,inner sep=1.1pt},
  proof label/.style={inner sep=1pt,font=\small}
}

\newcommand{\HanConstructionCoordinates}{%
  \coordinate (A1) at (5,-.6);
  \coordinate (A2) at (1.85,4);
  \coordinate (A3) at (-2.65,4);
  \coordinate (A4) at (-5,.6);
  \coordinate (A5) at (-1.85,-4);
  \coordinate (A6) at (2.65,-4);
  \foreach \i/\j in {1/2,2/3,3/4,4/5,5/6,6/1}
    \coordinate (B\i) at ($(A\i)!.5!(A\j)$);
  \foreach \i/\j/\lam/\muu in
      {1/6/.56/.46,2/1/.49/.59,3/2/.56/.44,
       4/3/.56/.46,5/4/.49/.59,6/5/.56/.44} {
    \coordinate (M\i) at ($(B\j)!.5!(B\i)$);
    \coordinate (P\i) at ($(A\i)!\lam!(B\j)$);
    \coordinate (Q\i) at ($(A\i)!\muu!(B\i)$);
    \coordinate (N\i) at ($(P\i)!{\lam/(\lam+\muu)}!(Q\i)$);
  }
}

\newcommand{\HanConstructionPaths}{%
  \draw[proof outline] (A1)--(A2)--(A3)--(A4)--(A5)--(A6)--cycle;
  \draw[proof midpoint] (B1)--(B2)--(B3)--(B4)--(B5)--(B6)--cycle;
  \foreach \i/\j in {1/6,2/1,3/2,4/3,5/4,6/5} {
    \draw[black!65,line width=.35pt] (A\i)--(M\i);
    \draw[proof body]
      (B\j) .. controls ($(B\j)!.62!(P\i)$) and ($(N\i)!.62!(P\i)$) .. (N\i)
           .. controls ($(N\i)!.62!(Q\i)$) and ($(B\i)!.62!(Q\i)$) .. (B\i);
    \fill (A\i) circle (1pt) (B\i) circle (1pt) (M\i) circle (1pt);
    \fill[red!80!black] (N\i) circle (1.1pt);
  }
  \fill (0,0) circle (1pt) node[proof label,below=2pt] {$O$};
  \foreach \i/\side in {1/right,2/above right,3/above left,4/left,
                          5/below left,6/below right}
    \node[proof label,\side=2pt] at (A\i) {$A_{\i}$};
  \foreach \i/\side in {1/right,2/above,3/left,4/left,5/below,6/right}
    \node[proof label,\side=2pt] at (B\i) {$B_{\i}$};
  \foreach \i/\side in {1/left,2/below,3/below,4/right,5/above,6/above}
    \node[proof label,\side=2pt] at (M\i) {$M_{\i}$};
}

\begin{document}

%%%%%%%%%%%%%%%%%%%%%%%%%%%%%%%%%%%%%%%%%%%%%%%%%%%%%%%%%%%%%%%%%%%%%%%%%%%%%%%%%%%%%%%%%%%%%%%%%%%%%%%%%%%%%%%%%%%%%%
\maketitle
\thispagestyle{empty}
\pagestyle{empty}

\begin{abstract}
For a given centrally symmetric convex disk $K$, denote the lattice packing and lattice covering densities of $K$ by $\delta_L(K)$ and $\theta_L(K)$, respectively.

In this paper we study the harmonic mean of these two quantities 
\begin{equation*}
\hm(K)=\frac{2\delta_L(K)\theta_L(K)}{\delta_L(K)+\theta_L(K)}.
\end{equation*}
We prove that $\hm(K)\le \sqrt{65}-7=1.062257748\ldots$ for every centrally symmetric convex disk $K$.
On the other hand, we exhibit a centrally symmetric convex disk $K_{t_0}$ for which $\hm(K_{t_0})=1.054077674\ldots$.
\end{abstract}
%%%%%%%%%%%%%%%%%%%%%%%%%%%%%%%%%%%%%%%%%%%%%%%%%%%%%%%%%%%%%%%%%%%%%%%%%%%%%%%%%%%%%%%%%%%%%%%%%%%%%%%%%%%%%%%%%%%%%%%%

%%%%%%%%%%%%%%%%%%%%%%%%%%%%%%%%%%%%%%%%%%%%%%%%%%%%%%%%%%%%%%%%%%%%%%%%%%%%%%%%%%%%%%%%%%%%%%%%%%%%%%%%%%%%%%%%%%%%%%%%
\begin{section}{\bf Introduction}\label{Intro}

In this paper, we consider arrangements of convex disks in
the Euclidean plane. A {\it convex disk} is a compact convex set
with nonempty interior; its area will be denoted by $A(K)$.
 An {\it arrangement} of congruent copies (translates) of a convex disk
$K$ is a family $\mathcal A$ of convex disks, each of which is
congruent to (is a translate of) $K$. The arrangement is a {\it
packing} if its members' interiors are mutually disjoint, and it is
a {\it covering} if the union of its members is the whole plane.
 
For any pair of independent vectors ${\mathbf u}$ and ${\mathbf v}$ in $\mathbb{R}^2$,
the lattice generated by ${\mathbf u}$ and ${\mathbf v}$ is the set of
vectors $L({\mathbf u},{\mathbf v})=\{n{\mathbf u}+m{\mathbf v}: n,m \;\; {\rm
integers} \}$. An arrangement of translates of $K$ by all vectors of
a lattice is a {\it lattice arrangement}. Thus we may have {\it
lattice packings} and {\it lattice coverings} of $\mathbb{R}^2$ with translates
of $K$.

The {\it density} of an arrangement $\mathcal A$ is, intuitively
speaking, the ratio between the sum of the areas of members of
$\mathcal A$ contained in an arbitrarily large region and the area
of the region and is rigorously defined by an appropriate limit (see
\cite {FTKu1, PaAg}).

Given a convex disk $K$, the packing density of $K$, denoted by
$\delta(K)$, is the maximum density of any packing with congruent
replicas of $K$. If we restrict ourselves to packings with
translates of $K$, or just to lattice packings, then the maximum
density defines the {\it translational packing density} of $K$ or
the {\it lattice packing density} of $K$, denoted by $\delta_T(K)$
and by $\delta_L(K)$, respectively. The analogous notions of the
{\it covering density, translational covering density, {\rm and}
lattice covering density} denoted by $\theta(K)$,
$\theta_T(K)$ and $\theta_L(K)$ respectively, are defined as
the minimum density of coverings of a corresponding type.

Obviously, the following inequalities hold for every convex disk $K$
\begin{equation*}
\delta_L(K)\le \delta_T(K)\le \delta(K)\le 1 \le \theta(K)\le
\theta_T(K) \le \theta_L(K).
\end{equation*}
For a given convex disk $K$, let $H_{min}$ denote a hexagon of
minimum area which contains $K$ and let $h_{max}$ denote a hexagon
of maximum area which is contained in $K$.

L. Fejes T\'{o}th \cite {L1} proved that for every convex disk $K$ we have
\begin{equation*}
\delta(K)\le A(K)/A(H_{min}) \quad {\rm and} \quad \theta_T(K)\ge
A(K)/A(h_{max}).
\end{equation*}
By a theorem of Dowker \cite {dowker}, if $K$ is centrally
symmetric, then $h_{max}$ and $H_{min}$ can be obtained by
inscribing in, respectively circumscribing about $K$ a {\it
centrally symmetric} hexagon. Since translates of any centrally
symmetric hexagon can be arranged to form a plane lattice tiling, it
immediately follows that for each centrally symmetric convex disk
$K$, we have:
\begin{equation}\label{packcoverhexag}
\delta(K)= \delta_L(K) = A(K)/A(H_{min})\quad {\rm and}\quad \theta_T(K)= \theta_L(K) = A(K)/A(h_{max}).
\end{equation}
It is conjectured (see \cite {L3}, p. 205) that
$\theta(K)= \theta_L(K)$ holds  for all centrally symmetric
convex disks $K$; this conjecture is supported by the partial
result of \cite {L1} about crossing-free coverings.

Improving previous results of Mahler and Ennola \cite
{mahler1,ennola}, Tammela \cite {tammela} proved that under the
assumption of central symmetry for $K$ we have
\begin{equation}\label{lowbounddelta}
\delta_L(K)\ge 0.892656\ldots
\end{equation}
\noindent The conjectured greatest lower bound for $\delta_L(K)$ over all
centrally symmetric convex bodies is
\begin{equation}\label{conjectured}
\delta_L(K_0)=(8-\sqrt{32}-\ln{2})/(\sqrt{8}-1)=0.90241418\ldots
\end{equation}
\noindent attained by the ``smoothed-octagon'' $K_0$ constructed by
Reinhardt in \cite {reinhardt}.

The analogous problem for coverings in the case of central symmetry
of $K$ has been settled as a corollary of a result proved by Sas
\cite{sas}. More precisely, the inequality
\begin{equation}\label{uppboundtheta}
\theta_L(K)\le 2\pi/\sqrt{27}
\end{equation}
\noindent holds for each centrally symmetric convex disk $K$, and
the equality occurs if and only if $K$ is an ellipse, which shows
that the above inequality is sharp.

%Let us  mention another related result of L. Fejes T\'{o}th (see \cite
%{L3}) which states that for every centrally symmetric
%convex disk $K$
%\begin{equation}\label{linkdeltatheta}
%\delta_L(K)/ \theta_L(K)\ge 3/4.
%\end{equation}

%The following theorem is due to Schmidt (\cite {schmidt}, see also
%\cite {gftothkup1}) and it will be used implicitly several times
%throughout this chapter.
%\begin{thm}[Schmidt]
%Given a convex disk $K$, the following conditions are equivalent:
%\begin{equation*}
%(i)\: \delta(K)=1\,;\hskip 1cm (ii)\:\theta(K)=1\,;\hskip 1cm
%(iii)\:
%K {\rm \: is \: a \: tile.}
%\end{equation*}
%\end{thm}

The reader interested in a more comprehensive account of the theory
of packing and covering, is referred to the survey papers of G.
Fejes T\'{o}th and W. Kuperberg \cite {FTKu1, FTKu2} and
to the book of Pach and Agarwal \cite {PaAg}.

\end{section}
%%%%%%%%%%%%%%%%%%%%%%%%%%%%%%%%%%%%%%%%%%%%%%%%%%%%%%%%%%%%%%%%%%%%%%%%%%%%%%%%%%%%%%%%%%%%%%%%%%%%%%%%%%%%%%%%%%%%%%%%%%%%%%%

\begin{section}{\bf The main problem and summary of previous results}\label{Problem}

Given a family $\mathcal C$ of convex disks let
$\Omega(\mathcal C)$ be the set of all pairs $(x,y)$ with the
property that there exists $K \in \mathcal C$ such that $\theta
(K)=x$ and $\delta (K)=y$; the set $\Omega_L (\mathcal C)$ is
defined analogously, with the difference that we restrict our
attention to lattice packings and coverings.

The problem of determining  $\Omega(\mathcal C)$ and
$\Omega_L(\mathcal C)$ is undoubtedly a very difficult one, even if
we restrict $\mathcal C$ to be the family of all {\em centrally
symmetric} convex disks (see for instance the gap between the
estimates (\ref {lowbounddelta}) and (\ref {conjectured})).

Questions regarding the sets $\Omega(\mathcal C)$ and
$\Omega_L(\mathcal C)$, where $\mathcal C$ is the set of all convex
disks, were raised by G. Fejes T\'{o}th and W. Kuperberg in \cite
{FTKu2, Ku1}.

Since every centrally symmetric convex disk can be approximated
arbitrarily close by a centrally symmetric polygon, a natural
approach is trying to determine $\Omega_L({\mathcal P}_{2n})$ where
${\mathcal P}_{2n}$ is the class of all centrally symmetric convex
polygons with $2n$ vertices.

Obviously, $\Omega_L({\mathcal P}_4)=\Omega_L({\mathcal
P}_6)=\{(1,1)\}$ since every parallelogram or centrally symmetric
hexagon tiles the plane in a lattice manner.

The following explicit expression of $\Omega_L({\mathcal P}_8)$ appears in \cite{Is2001}
{\small{
\begin{equation*}\
\left\{ (\theta, \delta):
1 \le \theta \le 4-2\sqrt{2},\hskip 0.2cm \frac
{5{\theta}^2-12 \theta+8}{2{\theta}^2-5\theta+4} \le
\delta \le \frac {\theta \left( \theta+4+\sqrt{{\theta}^2-8
\theta+8}\right)} {4\theta+2} \right\}.
\end{equation*}}}

The shape of $\Omega _L ({{\mathcal P}_8})$ suggested the following:

\begin{thm}\cite {Is2001, IK}\label{thmismailescu}
For every centrally symmetric convex disk $K$
\begin{align*}
(i)\quad&1-\delta _L (K)\le\theta _L (K)-1 \le 1.25 \sqrt {1-\delta _L (K)}\\
(ii)\quad&1\le \delta_L(K)\,\theta_L(K) \le \frac{8(13\sqrt{13}-35)}{81}=1.172559\ldots.
\end{align*}
\end{thm}
 The main result of this paper is given in the following
\begin{thm}\label{mainresultthm}
For every centrally symmetric convex disk $K$
\begin{equation}\label{mainresult}
\hm(K)=\frac{2\delta_L(K)\theta_L(K)}{\delta_L(K)+\theta_L(K)}\le \sqrt{65}-7=1.062257748\ldots.
\end{equation}
\end{thm}

The rest of the paper is organized as follows. In section \ref{Construction} we follow the ideas in \cite{IK} and present the main construction. In section \ref{Upper} we present an upper bound for the area of a convex disk in terms of a circumscribed dodecagon.
The next three sections contain our original contributions. 

Sections \ref{Balanced} and \ref{Unbalanced} prove the same bound in the balanced and unbalanced cases. The paper concludes with an example of a convex disk $K_{t_0}$ with relatively large $\hm(K_{t_0})$ and a question about the lower bound.

\end{section}
%%%%%%%%%%%%%%%%%%%%%%%%%%%%%%%%%%%%%%%%%%%%%%%%%%%%%%%%%%%%%%%%%%%%%%%%%%%%%%%%%%%%%%%%%%%%%%%%%%%%%%%%%%%%%
%%%%%%%%%%%%%%%%%%%%%%%%%%%%%%%%%%%%%%%%%%%%%%%%%%%%%%%%%%%%%%%%%%%%%%%%%%%%%%%%%%%%%%%%%%%%%%%%%%%%%%%%%%%%%%%%%%%%%%%%%%%%%%
%%%%%%%%%%%%%%%%%%%%%%%%%%%%%%%%%%%%%%%%%%%%%%%%%%%%%%%%%%%%%%%%%%%%%%%%%%%%%%%%%%%%%%%%%%%%%%%%%%%%%%%%%%%%%%%%%%%%%%%%%%%%%%
%%%%%%%%%%%%%%%%%%%%%%%%%%%%%%%%%%%%%%%%%%%%%%%%%%%%%%%%%%%%%%%%%%%%%%%%%%%%%%%%%%%%%%%%%%%%%%%%%%%%%%%%%%%%%%%%%%%%%%%%%%%%%%
%%%%%%%%%%%%%%%%%%%%%%%%%%%%%%%%%%%%%%%%%%%%%%%%%%%%%%%%%%%%%%%%%%%%%%%%%%%%%%%%%%%%%%%%%%%%%%%%%%%%%%%%%%%%%%%%%%%%%%%%%%%%%%
%%%%%%%%%%%%%%%%%%%%%%%%%%%%%%%%%%%%%%%%%%%%%%%%%%%%%%%%%%%%%%%%%%%%%%%%%%%%%%%%%%%%%%%%%%%%%%%%%%%%%%%%%%%%%%%%%%%%%%%%%%%%%%
\begin{section}{\bf The construction}\label{Construction}

In the next two sections we follow the presentation in \cite{IK}.
Let $K$ be a centrally symmetric convex disk having $O$ as its center. As already mentioned, a result of Dowker \cite{dowker}
implies the existence of a hexagon of minimum area containing $K$ which is also centrally symmetric with respect to $O$.
We allow redundant vertices in a hexagon. If a minimum circumscribed hexagon degenerates to a parallelogram,
then $K$ is that parallelogram. Otherwise a pair of opposite corners
outside $K$ could be cut off to give a centrally symmetric circumscribed
hexagon of smaller area. In the parallelogram case $\hm(K)=1$, so we
assume below that $H_{min}$ has six sides.

We will also need the following theorem proved by Chakerian and Lange in \cite{CL}.% (see also Day \cite{MMD}).
\begin{thm}
Let $K$ be a convex disk and $n >3$ a given integer. Let $P$ be a convex $n$-gon of minimum area containing $K$. Then the midpoints of the sides of $P$ lie on the boundary of $K$.
\end{thm}

Combining the two results above it follows that if $K$ has a symmetry center at $O$, there exists $H_{min}:=A_1A_2A_3A_4A_5A_6$, a hexagon of minimum area circumscribed about $K$ such that $H_{min}$ is also symmetric about $O$ and $H_{min}$ has the additional property that $B_1$, $B_2$, $B_3$, $B_4$, $B_5$ and $B_6$ - the midpoints of its sides - lie on the boundary of $K$. Please refer to
figure \ref{brianfig4}.

Following an idea of Ledermann and Mahler \cite
{LM}, it is convenient for our purposes to specify $H_{min}$ by the vectors
$2{\bf r}_1, 2{\bf r}_2, 2{\bf r}_3, -2{\bf r}_1,
-2{\bf r}_2, -2{\bf r}_3$ which form the sides of the circumscribed
hexagon of minimum area as shown in figure \ref{brianfig4}.

{\bfseries\begin{figurehere}
\begin{center}

\begin{tikzpicture}[x=.90cm,y=.90cm]
  \HanConstructionCoordinates
  \HanConstructionPaths
  \draw[proof cut,line width=.60pt] (N1)--(N2)--(N3)--(N4)--(N5)--(N6)--cycle;
  \foreach \i/\side in {1/left,2/below left,3/below right,4/right,5/above right,6/above left}
    \node[proof label,\side=3pt,text=red!80!black] at (N\i) {$N_{\i}$};

  % Each side is divided into its two half-side vectors.
  \foreach \i/\j/\vec/\side in {
    1/2/{\mathbf r_1}/above right,2/3/{\mathbf r_2}/above,
    3/4/{\mathbf r_3}/above left,4/5/{-\mathbf r_1}/below left,
    5/6/{-\mathbf r_2}/below,6/1/{-\mathbf r_3}/below right} {
    \foreach \start/\stop in {A\i/B\i,B\i/A\j} {
      \draw[brown!75!black,-{Stealth[length=3.8pt,width=3.1pt]},line width=.55pt]
        ($(\start)!.35!(\stop)$)--($(\start)!.58!(\stop)$);
      \node[proof label,\side=1pt] at ($(\start)!.55!(\stop)$) {$\vec$};
    }
  }
\end{tikzpicture}
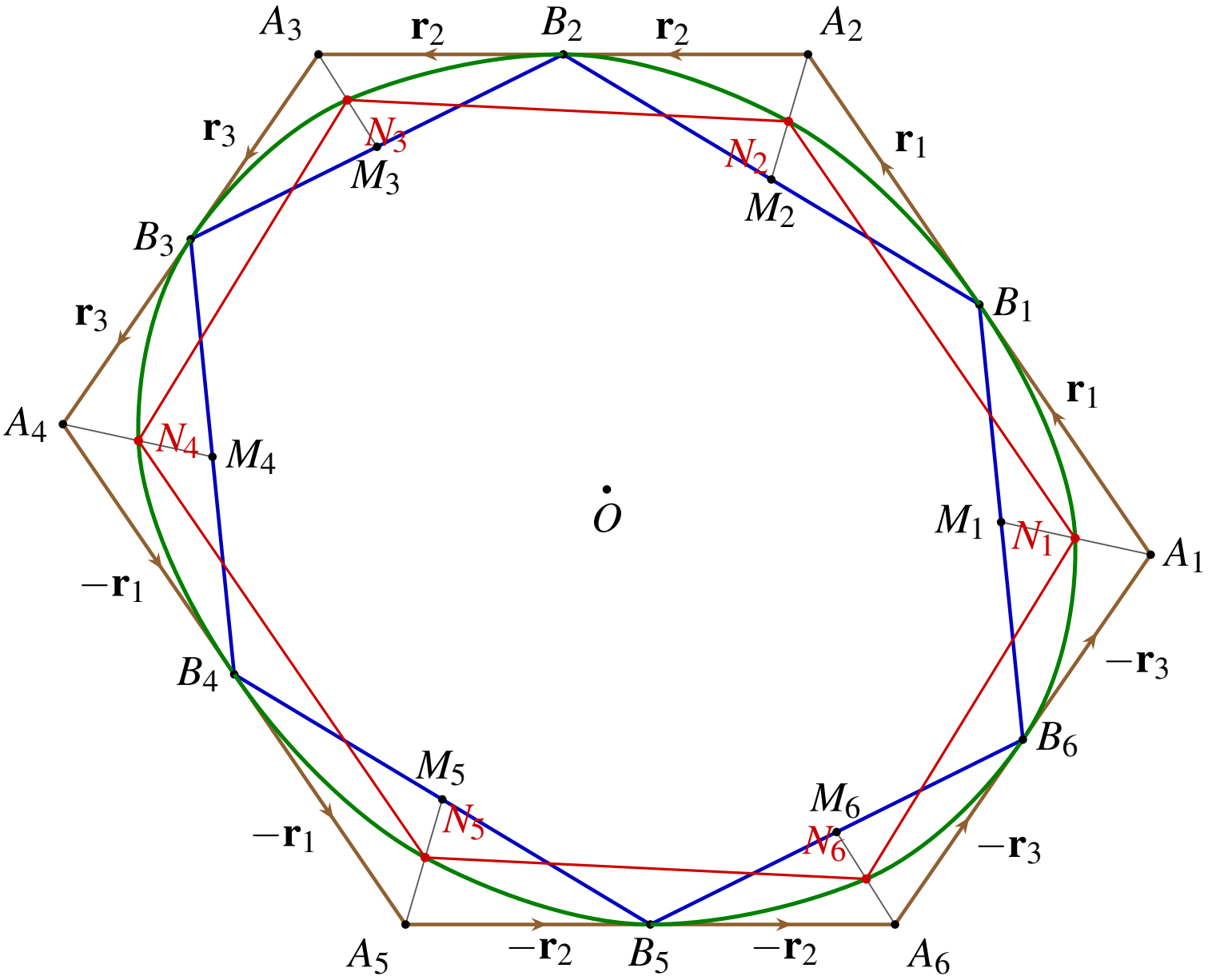
\caption{\small The main construction.}
\label{brianfig4}
\end{center}
\end{figurehere}
}

We will use the {\it outer product} operation of two vectors to express the area of various polygons.
The outer product $({\bf u}, {\bf v}):=u_1v_2-u_2v_1$ represents the {\it signed area} of the parallelogram formed
by the vectors ${\bf u}=(u_1,\,u_2)$ and ${\bf v}=(v_1,\,v_2)$. Let us recall the basic properties of outer product.
\begin{flushleft}
{\it a)} Skew-symmetry: $({\bf u},{\bf v})=-({\bf v},{\bf u}).$

{\it b)} Linearity: $(a{\bf u},{\bf v})=a\cdot ({\bf u},{\bf v}).$
\hskip .1cm and \hskip .1cm $({\bf u},{\bf v}+{\bf w})=({\bf u},{\bf
v})+({\bf u},{\bf w})$

{\it c)} Nondegeneracy: $({\bf u},{\bf v})=0$ if and only if ${\bf
u}$ and ${\bf v}$ are dependent.
\end{flushleft}

For an elementary presentation on the geometric applications of
the outer product the reader is referred to \cite {hausner}. From the convexity of the
hexagon $H_{min}$ it follows that the quantities
\begin{equation}\label{abc}
a:=({\bf r}_1, {\bf r}_2),\,\, b:=({\bf r}_2, {\bf r}_3),\,\,c:=({\bf r}_1, {\bf r}_3),
\end{equation}
are all positive.
With the notations above, the area of $H_{min}$ can be easily expressed as
\begin{align}\label{Hmin}
A(H_{min})=2A(A_1A_2A_3)+2A(A_1A_3A_4)&=(2{\bf r}_1,2{\bf r}_2)+(2{\bf r}_1+2{\bf r}_2,2{\bf r}_3)= \notag\\
&=4a+4b+4c.
\end{align}
Also, notice that from the convexity of $K$ it follows that the hexagon $h_1:=B_1B_2B_3B_4B_5B_6$ is contained in $K$.
Moreover, it is easy to compute the area of $h_1$ by removing from $H_{min}$ the triangles $B_1A_2B_2,\ldots, B_6A_1B_1$. It follows that
\begin{equation}\label{h1}
A(h_1)=A(B_1B_2B_3B_4B_5B_6)= 4(a+b+c)-a-b-c =3(a+b+c).
\end{equation}
Further, denote by $M_2$, $M_3,\ldots,\,M_1$ the midpoints of the sides of the hexagon $h_1$.
It is easy to see that
\begin{align*}
\overrightarrow{B_1M_2}&=\overrightarrow{M_2B_2}=\frac{1}{2}({\bf r}_1+{\bf r}_2),\,\,\,\,\,
\overrightarrow{B_2M_3}=\overrightarrow{M_3B_3}=\frac{1}{2}({\bf r}_2+{\bf r}_3),\\
\overrightarrow{B_3M_4}&=\overrightarrow{M_4B_4}=\frac{1}{2}({\bf r}_3-{\bf r}_1),\,\,\,\,\,
\overrightarrow{B_4M_5}=\overrightarrow{M_5B_5}=\frac{1}{2}(-{\bf r}_1-{\bf r}_2),\\
\overrightarrow{B_5M_6}&=\overrightarrow{M_6B_6}=\frac{1}{2}(-{\bf r}_2-{\bf r}_3),\,\,
\overrightarrow{B_6M_1}=\overrightarrow{M_1B_1}=\frac{1}{2}(-{\bf r}_3+{\bf r}_1).
\end{align*}

Finally, for every $i=\overline{1\ldots 6}$ denote by $N_i$ the intersection point between the segment $A_iM_i$ and the boundary of $K$. Denote by $x$ the ratio between the lengths of $A_2N_2$ and $A_2M_2$. Similarly, let $y$ be the ratio between the lengths of $A_3N_3$ and $A_3M_3$ and let $z$ be the ratio between the lengths of $A_4N_4$ and $A_4M_4$. Keeping in mind that the entire figure is symmetric about $O$ we have that:
\begin{align*}
\overrightarrow{A_2N_2}=x\overrightarrow{A_2M_2},\,\, \overrightarrow{A_5N_5}=x\overrightarrow{A_5M_5},\\
\overrightarrow{A_3N_3}=y\overrightarrow{A_3M_3},\,\, \overrightarrow{A_6N_6}=y\overrightarrow{A_6M_6},\\
\overrightarrow{A_4N_4}=z\overrightarrow{A_4M_4},\,\, \overrightarrow{A_1N_1}=z\overrightarrow{A_1M_1}.
\end{align*}
Obviously, $x,\,y,\,z \in[0,\,1]$.
A new hexagon contained in $K$ is formed: $h_2:=N_1N_2N_3N_4N_5N_6$. This hexagon appears in red in figure
\ref{brianfig4}. Notice that the sides of $h_2$ are not necessarily parallel to the sides of $H_{min}$.
Our next goal is to express the area of $h_2$ in terms of $a$, $b$, $c$, $x$, $y$ and $z$.

On one hand it is easy to see that
\begin{align*}
\overrightarrow{ON_2}&= \overrightarrow{OA_2}+\overrightarrow{A_2N_2}=-{\bf r}_2-{\bf r}_3+{\bf r}_1+\frac{x}{2}(-{\bf r}_1+{\bf r}_2),\\
\overrightarrow{ON_3}&= \overrightarrow{OA_3}+\overrightarrow{A_3N_3}=-{\bf r}_3+{\bf r}_1+{\bf r}_2+\frac{y}{2}(-{\bf r}_1+{\bf r}_3).
\end{align*}
From these, by using \eqref{abc} and the properties of the outer product we can find the area of triangle $ON_2N_3$.
\begin{equation*}
%2A(ON_2N_3)&
(\overrightarrow{ON_2},\,\overrightarrow{ON_3})=2(a+b)-\frac{x}{2}(2a+b-c)-\frac{y}{2}(a+2b-c)+\frac{xy}{4}(a+b-c).
\end{equation*}
Similarly, we can find expressions for the areas of triangles $ON_3N_4$ and $ON_4N_5$.
\begin{align*}
%2A(ON_3N_4)&=
(\overrightarrow{ON_3},\,\overrightarrow{ON_4})&=2(b+c)-\frac{y}{2}(2b+c-a)-\frac{z}{2}(b+2c-a)+\frac{yz}{4}(b+c-a),\\
%2A(ON_4N_5)&=
(\overrightarrow{ON_4},\,\overrightarrow{ON_5})&=2(c+a)-\frac{z}{2}(2c+a-b)-\frac{x}{2}(c+2a-b)+\frac{xz}{4}(c+a-b).
\end{align*}
Summing the last three equalities and using the central symmetry it follows that
\begin{equation}\label{h2}
A(h_2)=4(a+b+c)-2(ax+by+cz)+R/4, \quad \text{where}
\end{equation}
\begin{equation}\label{R}
R=xy(a+b-c)+yz(-a+b+c)+xz(a-b+c).
\end{equation}
At this point we have expressions for the areas of $H_{min}$, the hexagon of minimum area containing $K$, as well as
for the areas of $h_1$ and $h_2$, two centrally symmetric hexagons inscribed in $K$. We still need
to obtain an upper bound for $A(K)$.
\end{section}
%%%%%%%%%%%%%%%%%%%%%%%%%%%%%%%%%%%%%%%%%%%%%%%%%%%%%%%%%%%%%%%%%%%%%%%%%%%%%%%%%%%%%%%%%%%%%%%%%%%%%%%%%%%%%%%%%%%%%%%%

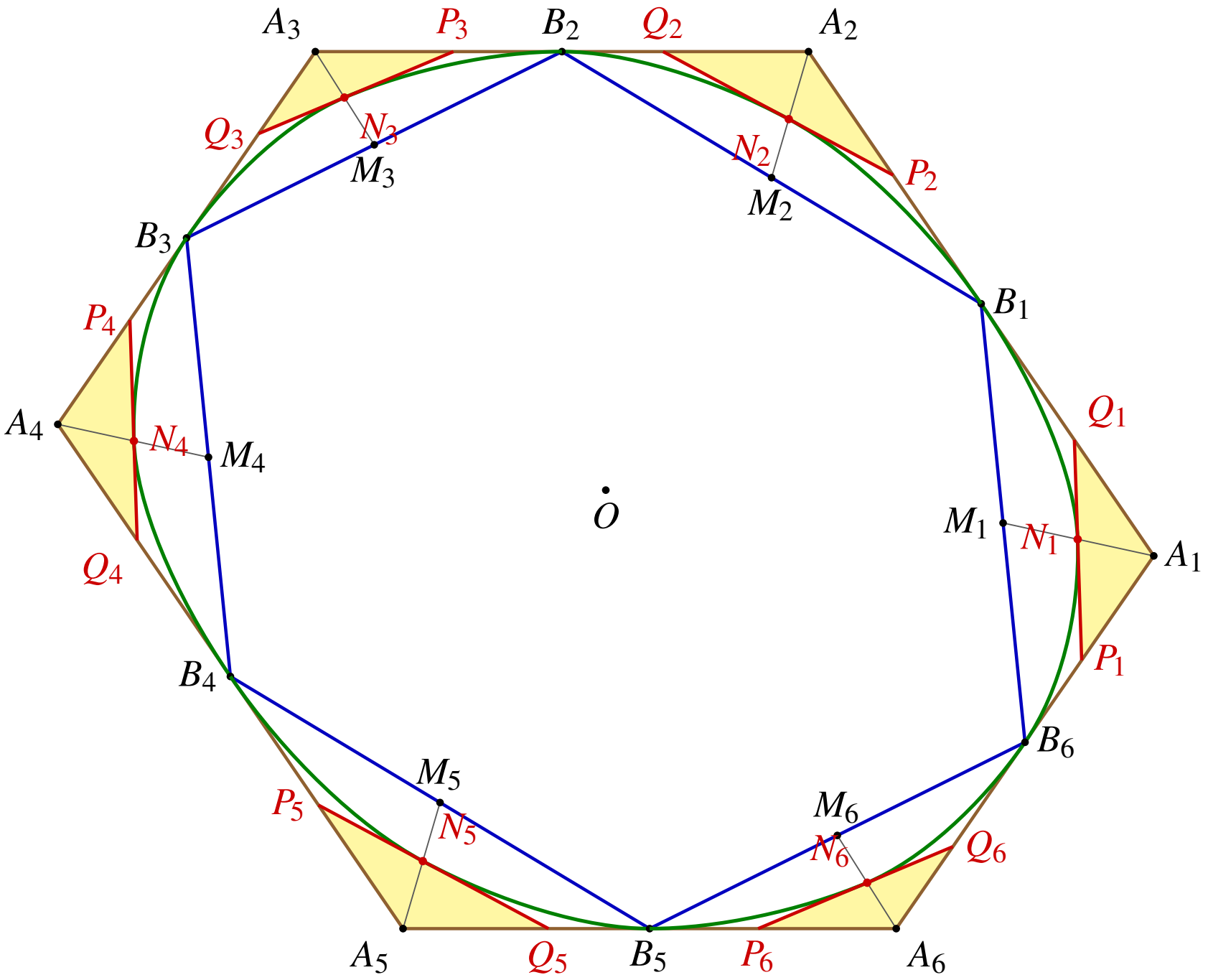
\begin{section}{\bf An upper bound for \texorpdfstring{$A(K)$}{A(K)}: cutting corners}\label{Upper}

For every $i=\overline{1\ldots 6}$ choose a supporting line of $K$ through $N_i$. Denote by $P_i$ and $Q_i$ the points where this supporting
line intersects the boundary of $H_{min}$ as shown in figure \ref {brianfig5}. By removing the triangles $P_iA_iQ_i$ from the circumscribed hexagon $H_{min}$ we obtain a dodecagon $D:=P_1Q_1P_2Q_2P_3Q_3P_4Q_4P_5Q_5P_6Q_6$ which contains $K$.
{\bfseries\begin{figurehere}
\begin{center}

\begin{tikzpicture}[x=1.01cm,y=1.01cm]
  \HanConstructionCoordinates
  \foreach \i in {1,...,6}
    \fill[yellow!45] (P\i)--(A\i)--(Q\i)--cycle;
  \HanConstructionPaths
  \foreach \i in {1,...,6}
    \draw[proof cut] (P\i)--(Q\i);
  \foreach \i/\side in {1/left,2/below left,3/below right,4/right,5/above right,6/above left}
    \node[proof label,\side=3pt,text=red!80!black] at (N\i) {$N_{\i}$};
  \foreach \i/\pside/\qside in {
    1/right/above right,2/right/above,3/above/left,
    4/left/below left,5/left/below,6/below/right} {
    \node[proof label,\pside=2pt,text=red!80!black] at (P\i) {$P_{\i}$};
    \node[proof label,\qside=2pt,text=red!80!black] at (Q\i) {$Q_{\i}$};
  }
\end{tikzpicture}
\caption{\small An upper bound for $A(K)$}
\label{brianfig5}
\end{center}
\end{figurehere}
}
Our next objective is to find an upper estimate for $A(D)$; this is going to be achieved by finding first a lower bound for the areas of the corner triangles $P_iA_iQ_i$.
Let us focus on one particular corner triangle, say $P_2A_2Q_2$. The reasoning for the other ones is absolutely similar.
Denote $P_2A_2 =\lambda{\bf r}_1$, $A_2Q_2=\mu{\bf r}_2$. Clearly, by convexity we have that $\lambda,\,\mu\in [0,\,1]$ - see fig
\ref {arrow}.
\bigskip
{\bfseries\begin{figurehere}
\begin{center}

\begin{tikzpicture}[x=1.22cm,y=1.22cm]
  \coordinate (A2) at (1.07,1.92);
  \coordinate (B1) at (3.65,-2.18);
  \coordinate (B2) at (-3.75,1.92);
  \coordinate (M2) at ($(B1)!.5!(B2)$);
  \coordinate (P2) at ($(A2)!.55!(B1)$);
  \coordinate (Q2) at ($(A2)!.48!(B2)$);
  \coordinate (N2) at ($(P2)!{.55/(.55+.48)}!(Q2)$);

  \fill[yellow!45] (P2)--(A2)--(Q2)--cycle;
  \draw[proof outline,line width=1.1pt] (B1)--(A2)--(B2);
  \draw[proof midpoint,line width=1pt] (B1)--(B2);
  \draw[black!65,line width=.5pt] (A2)--(M2);
  \draw[proof body,line width=1.1pt]
    (B2) .. controls ($(B2)!.63!(Q2)$) and ($(N2)!.63!(Q2)$) .. (N2)
         .. controls ($(N2)!.63!(P2)$) and ($(B1)!.63!(P2)$) .. (B1);
  \draw[proof cut,line width=1.05pt] (Q2)--(P2);

  \foreach \p/\lab/\side in {B1/{B_1}/below right,B2/{B_2}/left,A2/{A_2}/above right,M2/{M_2}/below}
    \fill (\p) circle (1.4pt) node[proof label,\side=2pt] {$\lab$};
  \foreach \p/\lab/\side in {P2/{P_2}/right,Q2/{Q_2}/above left,N2/{N_2}/below left}
    \fill[red!80!black] (\p) circle (1.35pt)
      node[proof label,\side=2pt] {$\lab$};

  \draw[brown!75!black,-{Stealth[length=5pt]}]
    ($(A2)!.3!(Q2)$)--($(A2)!.62!(Q2)$)
    node[midway,proof label,above=2pt] {$\mu\mathbf r_2$};
  \draw[brown!75!black,-{Stealth[length=5pt]}]
    ($(P2)!.3!(A2)$)--($(P2)!.62!(A2)$)
    node[midway,proof label,right=3pt] {$\lambda\mathbf r_1$};
  \foreach \start/\stop in {B1/M2,M2/B2}
    \draw[blue!75!black,-{Stealth[length=5pt]}]
      ($(\start)!.36!(\stop)$)--($(\start)!.56!(\stop)$)
      node[midway,proof label,below left=1pt] {$\tfrac12(\mathbf r_1+\mathbf r_2)$};

  \node[anchor=west] at (-3.74,-2.02)
    {$\overrightarrow{A_2N_2}=x\,\overrightarrow{A_2M_2}$};
\end{tikzpicture}
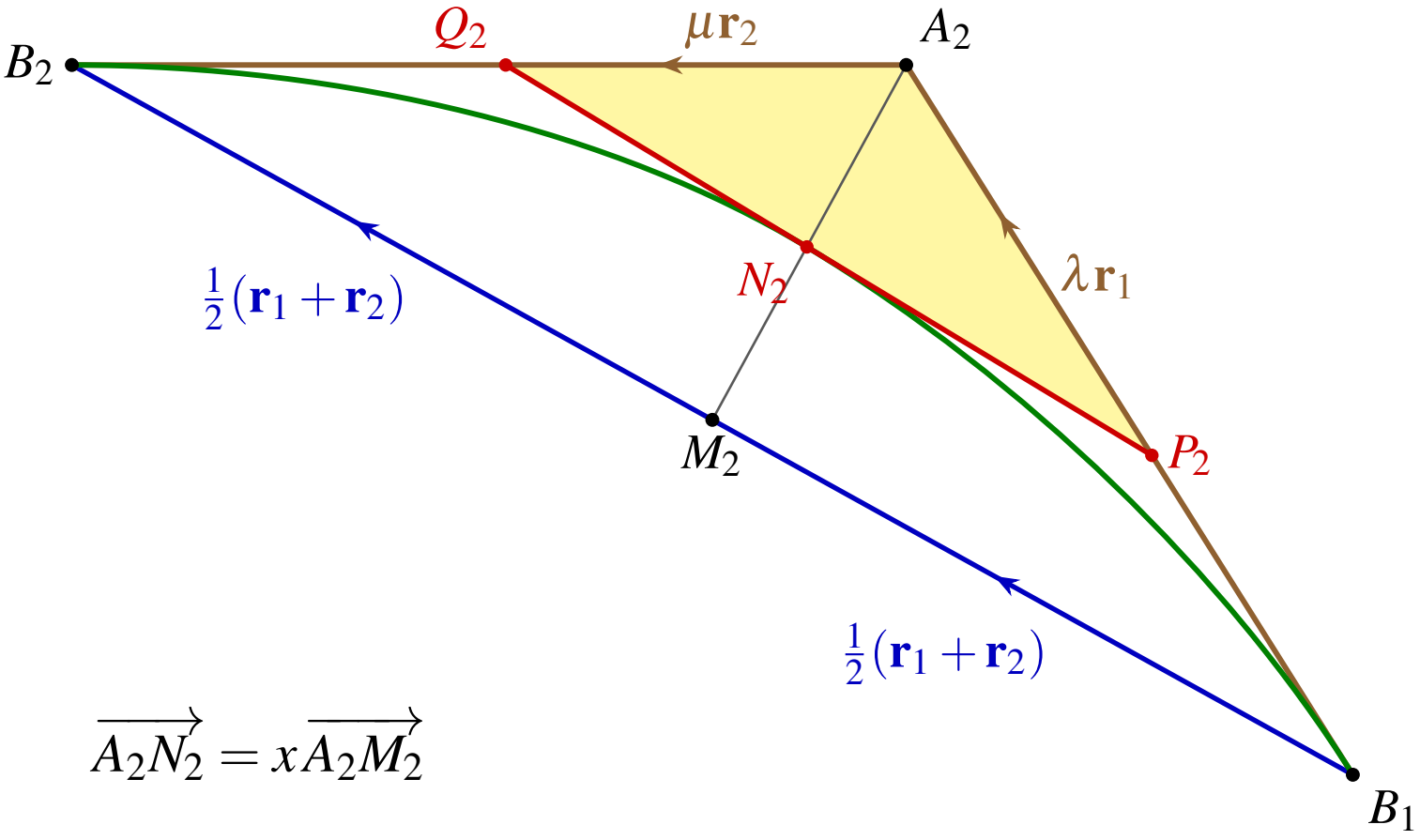
\caption{\small Estimating the area of a corner triangle.}
\label{arrow}
\end{center}
\end{figurehere}}
\bigskip
For $0<x<1$ the supporting line separates $A_2$ from $K$, and the two
intercepts lie between $A_2$ and the adjacent midpoints. Since
$\overrightarrow{A_2N_2}=\tfrac{x}{2}(-{\bf r}_1+{\bf r}_2)$, the
collinearity of $P_2,N_2,Q_2$ gives $2\lambda\mu=x(\lambda+\mu)$.
The arithmetic--geometric mean inequality gives
$\lambda\mu\ge x\sqrt{\lambda\mu}$, and therefore
\[
 2A(P_2A_2Q_2)=a\lambda\mu\ge ax^2.
\]
When $x=0$ the required cut area is zero, and when $x=1$ the line
$B_1B_2$ supports $K$ and gives $\lambda=\mu=1$.
Similarly, $2A(P_3A_3Q_3)\ge by^2$ and $2A(P_4A_4Q_4)\ge cz^2$.
The corner triangles have disjoint interiors, and the opposite triangles
give the same bounds by symmetry.

We thus obtained the desired upper bound on $A(D)$:
\begin{equation}\label{D}
A(K)\le A(D)\le A(H_{min})-\sum_{i=1}^6 A(P_iA_iQ_i)\le 4(a+b+c)-(ax^2+by^2+cz^2).
\end{equation}

\end{section}
%%%%%%%%%%%%%%%%%%%%%%%%%%%%%%%%%%%%%%%%%%%%%%%%%%%%%%%%%%%%%%%%%%%%%%%%%%%%%%%%%%%%%%%%%%%%%%%%%%%%%%%%%%%%%%%%%%%%%%%%%%%%%%%%%%%

%%%%%%%%%%%%%%%%%%%%%%%%%%%%%%%%%%%%%%%%%%%%%%%%%%%%%%%%%%%%%%%%%%%%%%%%%%%%%%%%%%%%%%%%%%%%%%%%%%%%%%%%%%%%%%%%%%%%
\begin{section}{\bf An upper bound for \texorpdfstring{$\hm(K)$}{hm(K)}: the balanced case}\label{Balanced}

Refer to the quantities $a$, $b$ and $c$ associated to the minimum circumscribed hexagon $H_{min}$ as
they are defined in equation \eqref{abc}.

\begin{df} We say that $H_{min}$ is {\it balanced} if $a\le b+c$, $b\le a+c$ and $c\le a+b$.
Otherwise, we say that $H_{min}$  is {\it unbalanced}.
\end{df}

\begin{thm}\label{balancedthm}
For every plane centrally symmetric convex disk $K$ such that $H_{min}(K)$ is balanced we have that
\begin{equation*}
\hm(K)=\frac{2\delta_L(K)\theta_L(K)}{\delta_L(K)+\theta_L(K)}\le \sqrt{65}-7=1.06225\ldots.
\end{equation*}
\end{thm}

\begin{proof}
We have that
\begin{equation*}
\frac{2}{1/\delta_L(K)+1/\theta_L(K)}=\frac{2A(K)}{A(H_{min})+A(h_{max})}\le \frac{2A(K)}{A(H_{min})+ A(h_2)}.
\end{equation*}

It would therefore be sufficient to show that
\begin{equation}\label{nts}
(\sqrt{65}-7)(A(H_{min})+A(h_2))\ge 2A(K).
\end{equation}
%Let us recall relations \eqref{Hmin}, \eqref{h2} and \eqref{D} which are going to be needed again
%\begin{align*}
%&A(H_{min})=4a+4b+4c\\
%&A(h_2)=4(a+b+c)-2(ax+by+cz)+\frac{1}{4}\left[xy(a+b-c)+yz(-a+b+c)+xz(a-b+c)\right]\\
%&A(K)\le 4(a+b+c)-(ax^2+by^2+cz^2).
%\end{align*}
Using relations \eqref{Hmin}, \eqref{h2}, \eqref{R}, and \eqref{D} into \eqref{nts} implies that it would suffice to prove the following
{\small
\begin{equation*}
(\sqrt{65}-7)\left(8(a+b+c)-2(ax+by+cz)+\frac{1}{4}R\right)\ge 8(a+b+c)-2(ax^2+by^2+cz^2)
\end{equation*}}

Let us introduce some new variables: 
\begin{equation*}
u:=y-x,\,\, v:=z-x,\,\, \text{and}\,\,  X:=x-\frac{9-\sqrt{65}}{2}.
\end{equation*} 
In terms of $a$, $b$, $c$, $X$, $u$ and $v$, the last inequality is equivalent to the following
{\small
\begin{align*}
&\frac{1+\sqrt{65}}{4}(a+b+c)X^2+\frac{1+\sqrt{65}}{2}(bu+cv)X\\
&\hspace{2em}{}+2b\,u^2+2c\,v^2+\frac{\sqrt{65}-7}{4}(b+c-a)\,uv\ge 0.
\end{align*}}
Regard the left hand term of the above inequality as a quadratic in $X$. Obviously, the leading coefficient is positive. If we can show that
the discriminant is non-positive then we are done. Computing the discriminant gives
%{\small
%\begin{align*}
%\Delta&=\left(\frac{1+\sqrt{65}}{2}(bu+cv)\right)^2-(1+\sqrt{65})(a+b+c)\cdot\left(2b\,u^2+2c\,v^2+\frac{\sqrt{65}-7}{4}(b+c-a)\,uv\right)=\\
%&= \alpha\, u^2+\beta\, v^2+\gamma\, uv,\qquad {\rm where}
%\end{align*}}
\begin{equation*}
Q=\alpha\, u^2+\beta\, v^2+\gamma\, uv,\qquad \text{where}
\end{equation*}
\begin{align*}
\alpha=&-\frac{1+\sqrt{65}}{4}\cdot b\left(8a+8c+(7-\sqrt{65})b\right)\\
\beta=&-\frac{1+\sqrt{65}}{4}\cdot c\left(8a+8b+(7-\sqrt{65})c\right)\\
\gamma=&-\frac{3\sqrt{65}-29}{2}\cdot\left(a^2-b^2-c^2+(7+\sqrt{65})bc\right).
\end{align*}
Balance gives $\alpha,\beta<0$. To check that $Q$ is negative definite, compute
\begin{align*}
\gamma^2-4\alpha\beta&=\frac{87\sqrt{65}-713}{2}(a+b+c)\cdot\\
&\cdot\left[a^2(b+c-a)+b^2(a+c-b)+c^2(a+b-c)+(98+12\sqrt{65})abc\right]
\end{align*}
This is negative: the prefactor is negative, $a,b,c$ are positive,
and balance makes $a+b-c$, $a+c-b$, and $b+c-a$ nonnegative.
\end{proof}
\end{section}

%%%%%%%%%%%%%%%%%%%%%%%%%%%%%%%%%%%%%%%%%%%%%%%%%%%%%%%%%%%%%%%%%%%%%%%%%%%
%%%%%%%%%%%%%%%%%%%%%%%%%%%%%%%%%%%%%%%%%%%%%%%%%%%%%%%%%%%%%%%%%%%%%%%%%%%
%%%%%%%%%%%%%%%%%%%%%%%%%%%%%%%%%%%%%%%%%%%%%%%%%%%%%%%%%%%%%%%%%%%%%%%%%%%
%%%%%%%%%%%%%%%%%%%%%%%%%%%%%%%%%%%%%%%%%%%%%%%%%%%%%%%%%%%%%%%%%%%%%%%%%%%
%%%%%%%%%%%%%%%%%%%%%%%%%%%%%%%%%%%%%%%%%%%%%%%%%%%%%%%%%%%%%%%%%%%%%%%%%%%
%%%%%%%%%%%%%%%%%%%%%%%%%%%%%%%%%%%%%%%%%%%%%%%%%%%%%%%%%%%%%%%%%%%%%%%%%%%
%%%%%%%%%%%%%%%%%%%%%%%%%%%%%%%%%%%%%%%%%%%%%%%%%%%%%%%%%%%%%%%%%%%%%%%%%%%
%%%%%%%%%%%%%%%%%%%%%%%%%%%%%%%%%%%%%%%%%%%%%%%%%%%%%%%%%%%%%%%%%%%%%%%%%%%
\begin{section}{\bf An upper bound for \texorpdfstring{$\hm(K)$}{hm(K)}: the unbalanced case}\label{Unbalanced}

\begin{thm}\label{unbalancedthm}
For every centrally symmetric convex disk $K$ such that $H_{min}$ is unbalanced, we have
\[
\hm(K)\le \sqrt{65}-7.
\]
\end{thm}

\begin{proof}
By relabeling, assume $a>b+c$. Extend the sides parallel to
$\mathbf r_1$ and $\mathbf r_2$ to form a parallelogram $P$ (Figure~\ref{unbalancedcut}). Since
$\mathbf r_3=-(b/a)\mathbf r_1+(c/a)\mathbf r_2$, the two triangles
in $P$ outside $H_{min}$ each have edge vectors, up to sign,
$2(b/a)\mathbf r_1$ and $2(c/a)\mathbf r_2$ meeting at a vertex of $P$.
Each triangle has area $2bc/a$.

Cut off the opposite corners $A_2,A_5$ of $P$ using the supporting
lines at $N_2,N_5$. Their total area is at least $ax^2$ by
Section~\ref{Upper}. For $x=0$, use $P$ itself. The resulting polygon has at most six sides, so minimality
gives $A(H_{min})\le A(P)-ax^2=A(H_{min})+4bc/a-ax^2$. Hence
\begin{equation}\label{geometricconstraint}
 a^2x^2\le 4bc.
\end{equation}

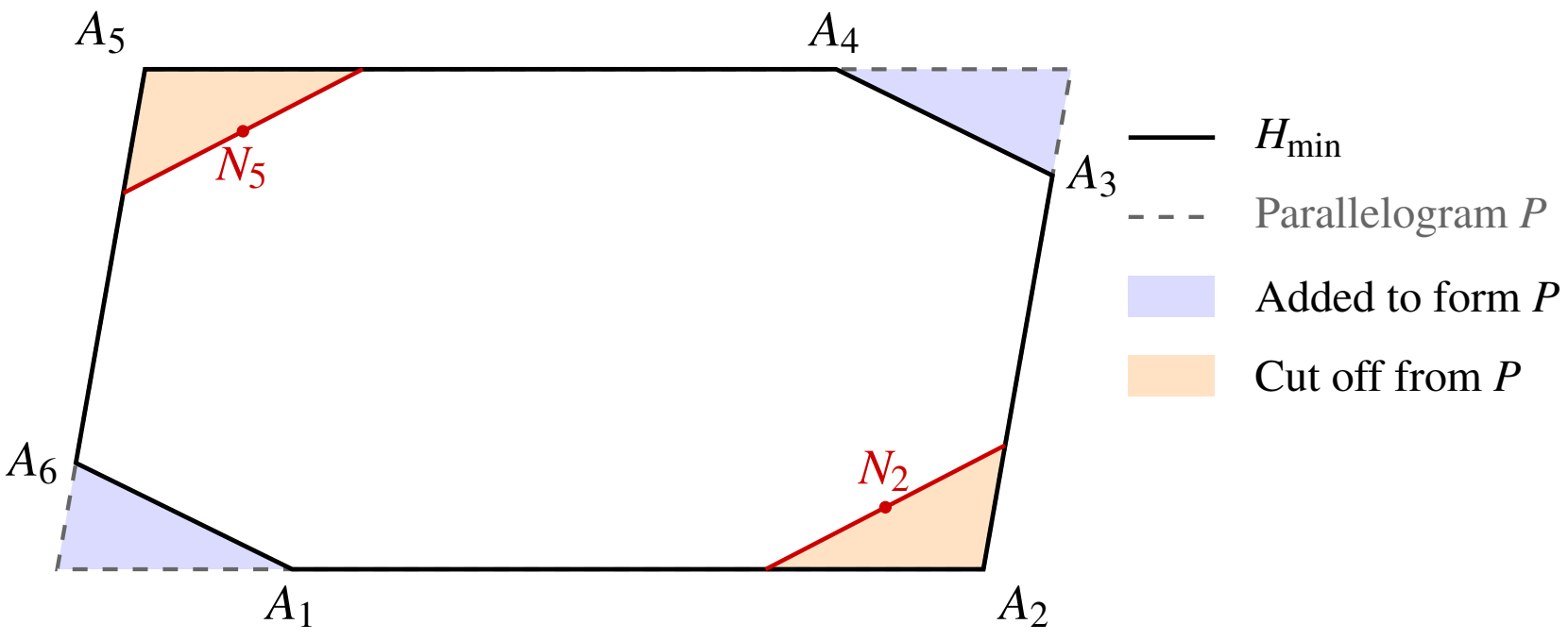
\begin{figure}[H]
\centering

\begin{tikzpicture}[x=2.42cm,y=2.42cm]
  % In the (r_1,r_2) basis, take b/a=.34 and c/a=.27.
  \begin{scope}[x={(2.42cm,0cm)},y={(.242cm,1.3794cm)}]
    \coordinate (A1) at (-2,0);
    \coordinate (A2) at (0,0);
    \coordinate (A3) at (0,2);
    \coordinate (A4) at (-.68,2.54);
    \coordinate (A5) at (-2.68,2.54);
    \coordinate (A6) at (-2.68,.54);
    \coordinate (V) at (0,2.54);
    \coordinate (W) at (-2.68,0);
    \coordinate (Q2) at (0,.63);
    \coordinate (P2) at (-.63,0);
    \coordinate (Q5) at (-2.68,1.91);
    \coordinate (P5) at (-2.05,2.54);
  \end{scope}
  \colorlet{addedarea}{blue!14}
  \colorlet{removedarea}{orange!23}
  \fill[addedarea] (A3)--(V)--(A4)--cycle (A6)--(W)--(A1)--cycle;
  \fill[removedarea] (Q2)--(A2)--(P2)--cycle (Q5)--(A5)--(P5)--cycle;
  \draw[black!60,dashed,line width=.8pt] (A2)--(V)--(A5)--(W)--cycle;
  \draw[line width=.9pt] (A1)--(A2)--(A3)--(A4)--(A5)--(A6)--cycle;
  \draw[proof cut] (Q2)--(P2) (Q5)--(P5);
  \fill[red!80!black] ($(Q2)!.5!(P2)$) circle (1.25pt)
       node[proof label,above=2pt] {$N_2$};
  \fill[red!80!black] ($(Q5)!.5!(P5)$) circle (1.25pt)
       node[proof label,below=2pt] {$N_5$};
  \foreach \i/\side in {1/below,2/below right,3/right,4/above,5/above left,6/left}
    \node[proof label,\side=2pt] at (A\i) {$A_{\i}$};

  \begin{scope}[shift={(.42,1.25)}]
    \draw[line width=.9pt] (0,0)--(.25,0)
      node[right=4pt,font=\footnotesize] {$H_{\min}$};
    \draw[black!60,dashed,line width=.8pt] (0,-.23)--(.25,-.23)
      node[right=4pt,font=\footnotesize] {Parallelogram $P$};
    \fill[addedarea] (0,-.52) rectangle (.25,-.40);
    \node[anchor=west,font=\footnotesize] at (.31,-.46) {Added to form $P$};
    \fill[removedarea] (0,-.75) rectangle (.25,-.63);
    \node[anchor=west,font=\footnotesize] at (.31,-.69) {Cut off from $P$};
  \end{scope}
\end{tikzpicture}

\caption{\small\textbf{The parallelogram $P$ and the cuts at $A_2$ and $A_5$.}}
\label{unbalancedcut}
\end{figure}
\pagebreak

Set $k=\sqrt{65}-7$, $\tau=(9-\sqrt{65})/2$ and $S=a+b+c$.
As in Section~\ref{Balanced}, put $X=x-\tau$, $u=y-x$ and $v=z-x$.
By \eqref{D} and \eqref{h2}, it suffices to prove that
\begin{align*}
 T&=k\bigl(A(H_{min})+A(h_2)\bigr)-2\bigl(4S-ax^2-by^2-cz^2\bigr)\\
  &=\frac{8+k}{4}SX^2+\frac{8+k}{2}(bu+cv)X
      +2(bu^2+cv^2)-\frac{k}{4}(a-b-c)uv
\end{align*}
is nonnegative.

\medskip
\noindent\textbf{Case 1. $x\ge 1/6$.}
Completing the square in $X$ gives
\[
 T\ge 2(bu^2+cv^2)-\frac{8+k}{4S}(bu+cv)^2
          -\frac{k}{4}(a-b-c)uv.
\]
The inequalities $(bu+cv)^2\le (b+c)(bu^2+cv^2)$ and
$2\sqrt{bc}\,|uv|\le bu^2+cv^2$ imply
\[
 T\ge\left(2-\frac{(8+k)(b+c)}{4S}
             -\frac{k(a-b-c)}{8\sqrt{bc}}\right)(bu^2+cv^2).
\]
Let $m=(b+c)/a$. Since $0<m<1$, \eqref{geometricconstraint} and
$x\ge 1/6$ give
\[
 2-\frac{(8+k)(b+c)}{4S}-\frac{k(a-b-c)}{8\sqrt{bc}}
 \ge \frac{8-km-6k(1-m^2)}{4(1+m)}
 \ge \frac{8-7k}{4(1+m)}>0.
\]
Thus $T\ge 0$.

\medskip
\noindent\textbf{Case 2. $x\le 1/6$.}
For fixed $x,y,z$, the expression $T$ is linear in $(a,b,c)$, and
\[
 (a,b,c)=b(1,1,0)+c(1,0,1)+(a-b-c)(1,0,0).
\]

For $(1,1,0)$ and $(1,0,1)$, the expression for $T$ reduces to
$2X^2+2W^2+(k/2)XW$, with $W=y-\tau$ and $W=z-\tau$, respectively.
This quadratic form is nonnegative because $k<8$.
For $(1,0,0)$, four times $T$ is $(8+k)(\tau-x)^2-kuv$.
Since $u,v\in[-x,1-x]$, we have $uv\le(1-x)^2$. The ratio
$(\tau-x)/(1-x)$ is positive and decreasing on $[0,1/6]$.
It suffices, therefore, to check that
\[
 (8+k)(\tau-1/6)^2> k(5/6)^2.
\]
Indeed, $1<k<8/7$ and $\tau>7/15$ give
$(8+k)(\tau-1/6)^2>81/100>50/63>k(5/6)^2$.
This proves $T\ge 0$ in the second case as well.

It follows that $2A(K)\le k(A(H_{min})+A(h_2))$. Since
$A(h_{max})\ge A(h_2)$, the desired bound follows.
\end{proof}

Theorems~\ref{balancedthm} and~\ref{unbalancedthm} prove
Theorem~\ref{mainresultthm}.

\end{section}

\begin{section}{\bf A convex disk \texorpdfstring{$K$}{K} with large \texorpdfstring{$\hm(K)$}{hm(K)}}

In the previous sections we proved an upper bound of $\sqrt{65}-7$ for the harmonic mean of the packing and covering densities of a centrally symmetric convex disk $K$. It is natural to ask how good this bound is. It can be easily seen that if $K$ is a circle we have that
$\delta_L(K)=\pi/2\sqrt{3}$ and $\theta_L(K)=2\pi/3\sqrt{3}$ which leads to
\begin{equation*}
\hm(K)=\frac{2}{1/\delta_L(K)+1/\theta_L(K)} =\frac{4\pi}{7\sqrt{3}}=1.03645\ldots.
\end{equation*}
We can get an even higher value if we take $K$ to be a centrally symmetric octagon with $\delta_L(K)=\frac{14-2\sqrt{7}}{9}$ and $\theta_L(K)=\frac{14-4\sqrt{7}}{3}$. In this case we have
\begin{equation*}
\hm(K)=\frac{2}{1/\delta_L(K)+1/\theta_L(K)} =\frac{20-4\sqrt{7}}{9}=1.04633\ldots.
\end{equation*}

Still, we can go even higher. Consider the convex disk obtained as the intersection between a regular hexagon of side $2$ and a circular disk of radius 
$R\in [\sqrt{3}, 2]$. This type of disk was considered by Kuperberg in \cite{kup2}.

Denote by $t=\sqrt{R^2-3}$, the half-length of the chord of the circle running along the boundary of the hexagon, and let $K_t$ the resulting disk - see figure \ref{kupdisk}.
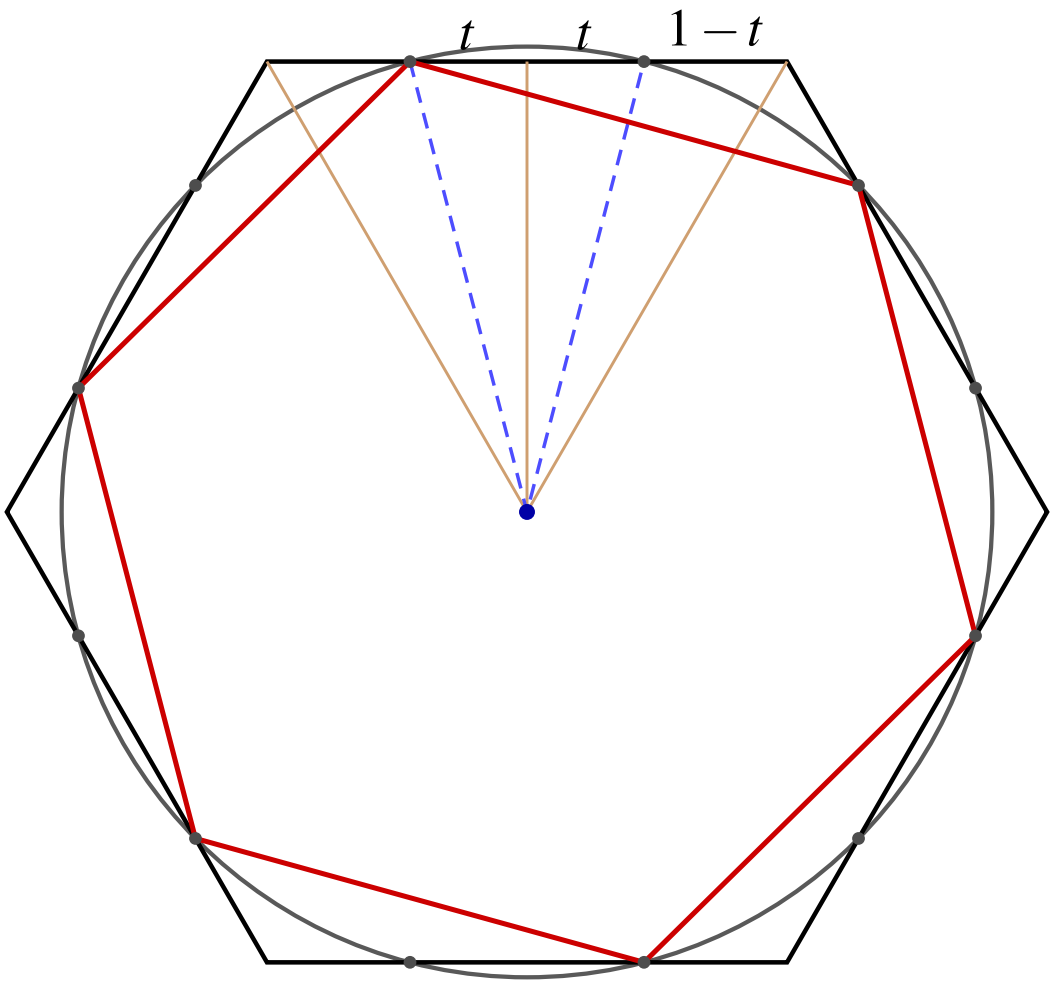
\begin{figure}[H]
\centering

\begin{tikzpicture}[x=1.72cm,y=1.72cm]
  \pgfmathsetmacro{\halfchord}{.45}
  \pgfmathsetmacro{\apothem}{sqrt(3)}
  \pgfmathsetmacro{\circleradius}{sqrt(3+\halfchord^2)}
  \pgfmathsetmacro{\contactangle}{atan(\halfchord/\apothem)}
  \coordinate (O) at (0,0);
  \coordinate (Top) at (0,\apothem);
  \coordinate (Left) at (-\halfchord,\apothem);
  \coordinate (Right) at (\halfchord,\apothem);
  \coordinate (TopLeft) at (-1,\apothem);
  \coordinate (TopRight) at (1,\apothem);

  \draw[black!65,line width=.8pt] (O) circle[radius=\circleradius];
  \draw[line width=.85pt]
    (0:2)--(60:2)--(120:2)--(180:2)--(240:2)--(300:2)--cycle;
  \draw[brown!75,line width=.55pt] (TopLeft)--(O)--(TopRight) (O)--(Top);
  \draw[blue!70,line width=.65pt,densely dashed] (Left)--(O)--(Right);
  \draw[proof cut,line width=.95pt]
    ({90+\contactangle}:\circleradius)
    \foreach \angle in {150,210,270,330,390}
      {-- ({\angle+\contactangle}:\circleradius)} --cycle;
  \foreach \angle in {30,90,150,210,270,330}{
    \fill[black!70] ({\angle+\contactangle}:\circleradius) circle (1.20pt);
    \fill[black!70] ({\angle-\contactangle}:\circleradius) circle (1.20pt);
  }
  \fill[blue!65!black] (O) circle (1.5pt);
  \path (Left)--(Top) node[midway,above=1pt,proof label] {$t$}
        (Top)--(Right) node[midway,above=1pt,proof label] {$t$}
        (Right)--(TopRight) node[midway,above=1pt,proof label] {$1-t$};
\end{tikzpicture}

\caption{\small{{\bf A convex disk as the intersection between a regular hexagon and a circle}}}
\label{kupdisk}
\end{figure}

It is easy to calculate that this convex disk has area 
\begin{equation*}
A(K_t)=\pi (t^2+3)+6\sqrt{3}t-6(t^2+3)\arctan(t/\sqrt{3})
\end{equation*}
while clearly, $A(H_{min})=6\sqrt{3}$ and $A(h_{max})=3\sqrt{3}(t^2+3)/2$.

It follows that 
\begin{equation*}
\hm(K_t)=\frac{4\sqrt{3}\,A(K_t)}{9(t^2+7)}.
\end{equation*}
This function has an absolute maximum at $t_0\approx 0.5270\ldots$ which is the solution of the equation $3\sqrt{3}t+12\arctan(t/\sqrt{3})=2\pi$.
It turns out that $\hm(K_{t_0})=2t_0=1.054077674\ldots$, which is what we announced in the abstract.

The area estimates \eqref{h2} and \eqref{D} give equality in the
algebraic bound at $a=b=c$ and $x=y=z=(9-\sqrt{65})/2$. Thus a better
upper bound would require a stronger area estimate, a larger inscribed
hexagon, or further restrictions on the parameters.

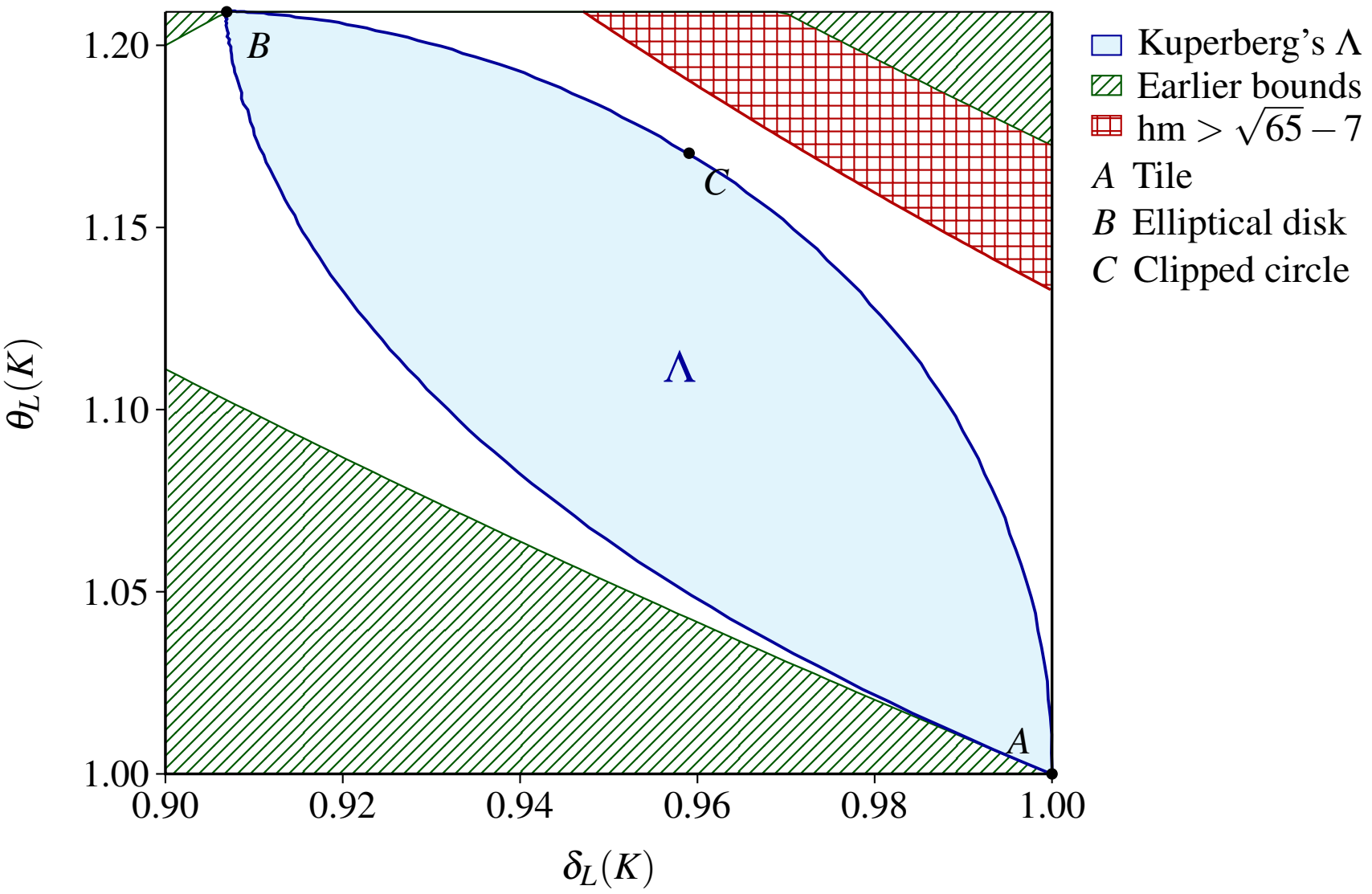
\begin{figure}[H]
\centering

\begin{tikzpicture}[
  declare function={
    kbound=sqrt(65)-7;
    maxcover=2*pi/(3*sqrt(3));
    maxproduct=8*(13*sqrt(13)-35)/81;
    earlier(\x)=min(maxcover,4*\x/3,maxproduct/\x);
    harmonic(\x)=kbound*\x/(2*\x-kbound);
    clippedarea(\t)=pi*(\t^2+3)+6*sqrt(3)*\t
                     -6*(\t^2+3)*rad(atan(\t/sqrt(3)));
    alphax(\t)=clippedarea(\t)/(6*sqrt(3));
    alphay(\t)=clippedarea(\t)/(3*sqrt(3)*(\t^2+3)/2);
    betaangle(\t)=pi/6-rad(asin(\t/2));
    betax(\t)=sqrt(3)*(betaangle(\t)+\t/sqrt(4-\t^2));
    betay(\t)=((4-\t^2)*betaangle(\t)+\t*sqrt(4-\t^2))/sqrt(3);
    redstart=kbound*maxcover/(2*maxcover-kbound);
  },
  density green/.style={pattern=north east lines,pattern color=green!35!black},
  density red/.style={pattern=grid,pattern color=red!70!black},
  font=\footnotesize
]
  \colorlet{leafblue}{blue!60!black}
  \colorlet{leaffill}{cyan!10}
  \begin{scope}[x=73cm,y=30cm,shift={(-.9,-1)}]
    % The hatch patterns are drawn on white. The plot ends at maxcover,
    % so the horizontal covering bound lies on the frame.
    \path[density green]
      (.90,1)--(1,1)--plot[domain=1:.90,samples=65] (\x,{1/\x})--cycle;
    \path[density green]
      (.90,{maxcover})--(1,{maxcover})--plot[domain=1:.90,samples=85] (\x,{earlier(\x)})--cycle;
    \draw[green!35!black,line width=.42pt]
      plot[domain=.90:1,samples=65] (\x,{1/\x});
    \draw[green!35!black,line width=.42pt]
      plot[domain=.90:1,samples=85] (\x,{earlier(\x)});

    % The red region obeys the earlier upper bounds but violates hm <= kbound.
    \path[density red]
      plot[domain=redstart:1,samples=65] (\x,{harmonic(\x)})
      --plot[domain=1:redstart,samples=65] (\x,{earlier(\x)})--cycle;
    \draw[red!70!black,line width=.65pt]
      plot[domain=redstart:1,samples=65] (\x,{harmonic(\x)});

    \filldraw[fill=leaffill,draw=leafblue,line width=.7pt]
      plot[domain=0:1,samples=100,variable=\t] ({alphax(\t)},{alphay(\t)})
      --plot[domain=1:0,samples=100,variable=\t] ({betax(\t)},{betay(\t)})--cycle;

    % The right-hand boundary is delta_L=1.
    \draw[line width=.65pt] (.90,{maxcover})--(.90,1)--(1,1)--(1,{maxcover});
    \draw[line width=.4pt] (.90,{maxcover})--(1,{maxcover});

    \foreach \x/\lab in {.90/0.90,.92/0.92,.94/0.94,.96/0.96,.98/0.98,1/1.00}
      \draw (\x,1)--++(0pt,-2.2pt) node[below,inner sep=1.7pt] {\lab};
    \foreach \y/\lab in {1/1.00,1.05/1.05,1.10/1.10,1.15/1.15,1.20/1.20}
      \draw (.90,\y)--++(-2.2pt,0pt) node[left,inner sep=1.4pt] {\lab};
    \node[below=14pt] at (.95,1) {$\delta_L(K)$};
    \node[rotate=90,above=25pt] at (.90,1.107) {$\theta_L(K)$};

    \fill (1,1) circle (1.35pt) node[above left=1pt] {$A$};
    \fill ({alphax(0)},{alphay(0)}) circle (1.35pt) node[below right=1pt] {$B$};
    \fill ({alphax(.5270388372)},{alphay(.5270388372)})
      circle (1.35pt) node[below right=-.2pt] {$C$};
    \node[leafblue,font=\normalsize] at (.958,1.112) {$\Lambda$};
  \end{scope}
  \begin{scope}[shift={(7.63,6.00)}]
    \filldraw[fill=leaffill,draw=leafblue] (0,-.08) rectangle (.24,.08);
    \node[anchor=west,inner sep=1pt] at (.33,0) {Kuperberg's $\Lambda$};
    \draw[density green,draw=green!35!black] (0,-.41) rectangle (.24,-.25);
    \node[anchor=west,inner sep=1pt] at (.33,-.33) {Earlier bounds};
    \draw[density red,draw=red!70!black] (0,-.74) rectangle (.24,-.58);
    \node[anchor=west,inner sep=1pt] at (.33,-.66) {$\mathrm{hm}>\sqrt{65}-7$};
    \node[anchor=north west,align=left,inner sep=0pt] at (0,-.95)
      {$A$ \,Tile\\$B$ \,Elliptical disk\\$C$ \,Clipped circle};
  \end{scope}
\end{tikzpicture}

\vspace{-0.5cm}
\caption{\small{{\bf A large subset of $\Omega_L(\mathcal{C})$ (the shaded region $\Lambda$) and regions disjoint from $\Omega_L(\mathcal{C})$ (hatched or crosshatched). The status of the white regions with respect to $\Omega_L(\mathcal{C})$ is currently unknown.}}} 
 
\label{diagram}
\end{figure}
 Figure \ref{diagram} summarizes the current knowledge regarding the set $\Omega_L(\mathcal{C})$. Kuperberg \cite{kup2} identified $\Lambda$, a large subset of $\Omega_L(\mathcal{C})$. The point $C$ lying on the upper boundary of $\Lambda$ corresponds to the convex disk $K_{t_0}$ constructed earlier. 
 The point $A(1,1)$ corresponds to tiles, while the point $B$ corresponds to elliptical disks. The hatched areas represent regions which are disjoint from $\Omega_L(\mathcal{C})$ while the  crosshatched region in the upper right corner illustrates the progress we achieved in this paper. 

In \cite{IK} the authors prove that for every centrally symmetric $K$ we have that $\delta_L(K)\theta_L(K)\ge 1$. The proof uses the Brunn-Minkowski theorem. An interesting open question is whether the stronger inequality
\begin{equation*}
\frac{2}{1/\delta_L(K)+1/\theta_L(K)}\ge 1
\end{equation*}
holds as well. We believe this is true but at this point we are unable to prove it.

\end{section}
\thispagestyle{empty}

%\clearpage

\end{document}